\documentclass[11pt,a4paper]{article}
\usepackage[T1]{fontenc}
\usepackage[utf8]{inputenc}
\usepackage{lmodern}
\usepackage[margin=2.6cm]{geometry}
\usepackage{amsmath,amssymb,amsthm}
\usepackage{booktabs}
\usepackage{enumitem}
\usepackage{microtype}
\usepackage{xcolor}
\usepackage[colorlinks=true,linkcolor=blue!50!black,citecolor=blue!50!black,urlcolor=blue!50!black]{hyperref}

\newtheorem{theorem}{Theorem}
\newtheorem{lemma}{Lemma}
\newtheorem{proposition}{Proposition}
\theoremstyle{definition}
\newtheorem{definition}{Definition}
\theoremstyle{remark}
\newtheorem{remark}{Remark}

\newcommand{\Z}{\mathbb{Z}}
\newcommand{\F}{\mathbb{F}}
\newcommand{\N}{\mathrm{N}}
\newcommand{\Tr}{\mathrm{Tr}}
\newcommand{\Rg}{\mathcal{R}}
\newcommand{\jac}[2]{\left(\frac{#1}{#2}\right)}
\newcommand{\gen}[1]{\langle #1\rangle}
\newcommand{\MR}{\textsc{mr}}
\DeclareMathOperator{\ord}{ord}

\newcommand{\repo}{\url{https://github.com/AlperTheKing/fast-primality}}
\newcommand{\commit}{\texttt{c80c651} (tag \texttt{paper-v1})}
\newcommand{\CERTSENTENCE}{All 424 were afterwards proved prime by elliptic-curve primality proving (ECPP): certificates were produced with the development version of FLINT~\cite{FLINT} and checked with PARI/GP~\cite{PARI}.}
\newcommand{\ECPPSENTENCE}{On the same machine, with one worker and no other heavy job running, the elliptic-curve prover of the development version of FLINT~\cite{FLINT} took on average 0.027, 0.25, 3.5 and 56 seconds on the first ten primes of the panel at 512, 1024, 2048 and 4096 bits (proof only, without checking the certificate), while A4 took 0.21, 1.5, 5.9 and 44 milliseconds on the same primes at $2^{-128}$; a proof cost about 130, 170, 590 and 1270 times as much. In an earlier measurement on three primes per size, also with one worker, CM~0.4.4~\cite{Enge24} and PARI/GP~2.19.1~\cite{PARI} were up to 1.3 and 2.6 times slower than FLINT's prover. The certificates of the 8192-bit primes of the panel took about half an hour each, with up to fourteen provers running at the same time.}
\newcommand{\CERTLOC}{The SHA-256 hashes of all 848 inputs of the two panels and of their ECPP certificates are in \nolinkurl{speedup/anchor4/data/ecpp_index.jsonl}; the certificates themselves are attached to the release \texttt{paper-v1} of the repository, \url{https://github.com/AlperTheKing/fast-primality/releases/tag/paper-v1}.}

\title{A probable-prime test with a proven per-input error bound\\ from anchored roots of unity}
\author{Alper Ferudun}
\date{29 November 2026}

\begin{document}
\maketitle

\begin{abstract}
We describe A4, a probabilistic primality test with one-sided error. A prime is never rejected. For every composite $n$ the answer ``probable prime'' has probability at most $2^{-e}$ over the random choices of the test (independent, uniform and unknown to whoever chose $n$), where $e\ge k$ is computed from $n$ before any random choice and printed with the answer. The test takes roots of unity from the small prime factors of $n-1$ and $n+1$ that trial division finds, verifies with one or two fixed exponentiations that their orders are exact modulo every prime divisor of $n$, and requires random elements of $(\mathbb Z/n)^*$ and of a quadratic extension to project into the cyclic groups that these roots generate. From about 1000 bits on (for $k=128$), one Frobenius condition settles composites with at most four prime factors, by the estimates of Damg{\aa}rd and Frandsen; for five or more, the logarithms of the verified orders, summed over the rounds, must reach $k/4$. On 424 random primes of 512 to 8192 bits, drawn after the planner of version~1 was tuned, a decision with the proven bound $2^{-128}$ cost 5.4 to 7.7 Miller--Rabin rounds on average, against 19 to 26 for Seysen's SQFT3 in the same arithmetic and 64 for Miller--Rabin itself; A4 was faster than SQFT3 on 423 of the 424 primes. Baillie--PSW, which has no proven bound, was 2 to 3 times faster than A4, and SQFT3 rejected products of two random primes slightly faster. Inputs whose $n^2-1$ has few small prime factors gain nothing. The ingredients are published; the contributions are their combination under one exponent proved for each input from the orders verified on both sides of $n$, three refinements, their proofs, and measurements. The counting lemmas and the acceptance sets of the program were checked by exhaustive enumeration on small moduli.
\end{abstract}

\section{Introduction}\label{sec:intro}

\paragraph{The problem.} Given one odd integer $n$, decide whether it is prime, with an error probability that is proved for \emph{every} $n$. This is the situation of a program that receives a number it did not generate: a Diffie--Hellman modulus or an RSA prime to be validated, for instance. The composite may have been chosen to pass the test, so the average-case bounds that hold for random inputs~\cite{DLP93} do not apply; libraries that relied on them were shown to accept composites constructed for the purpose~\cite{AMPS18}.

The standard answer is the Miller--Rabin test~\cite{Miller76,Rabin80}: a composite passes one round with a random base with probability at most $1/4$~\cite{Rabin80,Monier80}, so an error bound of $2^{-128}$ takes 64 rounds, each a modular exponentiation. Sixty-four rounds with random bases are the choice of~\cite{MP20} for a test that has to be safe on adversarial inputs. Quadratic Frobenius tests reach a smaller error per unit of work. Grantham's test~\cite{Grantham98} has error below $1/7710$ per round after trial division, at the cost of three Miller--Rabin rounds. The extended test of Damg{\aa}rd and Frandsen~\cite{DF06} has error at most $256/331776^{t}$ after $t$ rounds of two to three Miller--Rabin rounds each (for $n\ge2^{42}$ or $n$ without prime factors up to 118), and Seysen's simplified test SQFT3~\cite{Seysen05} has error at most $16/331776^{t}$ for $n$ without prime factors below 200 (in an unrefereed preprint). In both, $331776=24^4$: every round is tested against roots of unity of order 24, which exist in a quadratic extension for every $n$ prime to 6, and the exponent 4 comes from composites with five prime factors. With $t=8$ rounds SQFT3 gives $2^{-142}$. The Baillie--PSW test~\cite{BW80,PSW80}, used by many libraries and computer algebra systems, consists of one Miller--Rabin round and one Lucas test; in FLINT's implementation~\cite{FLINT} it took 1.7 to 3.3 of our Miller--Rabin rounds on the primes of our panel (Section~\ref{sec:measure}). No composite that passes it is known (none below $2^{64}$~\cite{BFW21}), and no error bound is proved for it.

\paragraph{The idea.} The order 24 is the part of $n^2-1$ that is known in advance for all $n$. For a particular $n$, trial division finds more: the small primes $q$ that divide $n-1$ or $n+1$. If $q^v\,\|\,n-1$ and an element $g$ modulo $n$ satisfies $g^{q^v}=1$ and $\gcd(g^{q^{v-1}}-1,n)=1$, then $g$ has order exactly $q^v$ modulo every prime divisor $p$ of $n$. This is the condition of Pocklington's theorem~\cite{Pocklington14,BLS75}. We call such a $g$ an \emph{anchor}. A random base $b$ then has to satisfy $b^{(n-1)/q^v}\in\gen{g}$. For a prime $n$ this always holds. For a composite with $\omega$ distinct prime factors the left side is, locally at each prime, an independent uniform element of a cyclic group of order $q^v$, and the $\omega$ local values agree with one power of $g$ with probability $q^{v(1-\omega)}$. The same works for the primes of $n+1$ in the norm-one group of a quadratic extension of $\Z/n$. With anchors of total order $D$ one round has error about $D^{1-\omega}$ in place of $24^{1-\omega}$, and for a random $n$ trial division typically supplies 15 to 25 bits of such order.

\paragraph{The test.} A4 consists of trial division, one or two fixed exponentiations that produce and verify the anchors (they already reject almost every composite), one \emph{ring round} (a random element $z$ of the quadratic extension must satisfy the Frobenius condition $z^n=\bar z$ of~\cite{Grantham01} and have its projections in the anchored groups) and a few \emph{scalar rounds} (a random base must have its projections in the anchored groups of $n-1$; one such round costs one Miller--Rabin round). The number of rounds is planned from the anchors that were found, and the exponent $e$ of Theorem~\ref{thm:main} is evaluated exactly for this plan. If the anchors are too small for the plan to beat SQFT3, the input is handed to SQFT3.

\paragraph{Results.} Table~\ref{tab:summary} gives the measured cost on random primes; Section~\ref{sec:measure} has the details and the limits of these numbers. At equal proven bound A4 took 8 to 17 times less time than Miller--Rabin and 3.3 to 5.2 times less than SQFT3, and it was faster than SQFT3 on 423 of the 424 primes at each target. FLINT's Baillie--PSW test, which has no proven bound, was 2.0 to 3.2 times faster than A4 at $2^{-128}$. A product of two random primes is rejected after about one Miller--Rabin round, slightly later than by SQFT3.

\begin{table}[ht]
\centering
\begin{tabular}{lrrrrr}
\toprule
bits of $n$ & 512 & 1024 & 2048 & 4096 & 8192\\
\midrule
A4, error $\le2^{-128}$ & 7.7 & 6.9 & 5.4 & 5.4 & 5.5\\
SQFT3, 8 rounds & 25.7 & 23.7 & 21.6 & 19.9 & 19.3\\
Miller--Rabin & 64 & 64 & 64 & 64 & 64\\
\midrule
A4, error $\le2^{-256}$ & 11.5 & 10.2 & 7.6 & 7.9 & 8.0\\
SQFT3, 15 rounds & 47.7 & 44.1 & 39.8 & 36.6 & 35.5\\
Miller--Rabin & 128 & 128 & 128 & 128 & 128\\
\bottomrule
\end{tabular}
\caption{Mean cost of one decision on random primes, in units of one Miller--Rabin round on the same input in the same arithmetic. One hundred primes per size (24 at 8192 bits).}
\label{tab:summary}
\end{table}

\paragraph{What is new and what is not.} Every ingredient is published. Anchors verified by the Pocklington condition are classical~\cite{BLS75,Lenstra85}. Testing a random base against a verified root of unity of order $r\mid n-1$ is the generalized strong test of Berrizbeitia and Berry~\cite{BB00}, who also treat roots whose order is below the full power of $q$ in $n-1$, with an exact count of the liars~\cite[Definition~2.1, Lemma~2.8, Proposition~2.9]{BB00}, and discuss obtaining the root from a first base. A reference root computed from a fixed base before the random rounds appears in M\"uller's tests~\cite{Mueller01,Mueller03} and in SQFT3. Roots of unity in a quadratic extension that every later round must reproduce are the mechanism of the tests of Damg{\aa}rd--Frandsen and Seysen, and the case distinction of our main theorem is that of their worst-case bounds. Couveignes, Ezome and Lercier~\cite{CEL12} combine Miller--Rabin rounds and one test in an extension under one error bound, build the extension on a root of unity whose order they verify by the unit test, and choose their parameters for the given $n$ from a cost model. Section~\ref{sec:related} gives the precise relations. What we add is mainly this: the orders verified on both sides of $n$, at every small prime of $n-1$ and $n+1$ and from fixed elements, on the scalar side and in the norm-one group, enter together into one error exponent that is computed and proved for the scalar and ring rounds of the input at hand. Besides, three refinements adapted from these works to that setting (anchors of partial order in the scalar and the ring rounds, the full 2-part of $n^2-1$ for $n\equiv1\bmod4$, and one more anchor learnt from the first random round), with their proofs, and the measurements.

\paragraph{Limits.} The numbers of Table~\ref{tab:summary} are means over random primes. The method cannot help an input whose $n^2-1$ has almost no small prime factors; such inputs are handed to SQFT3 and cost a little more than SQFT3 alone (Section~\ref{sec:fallback}). We timed random primes and products of two random primes; safe primes and the constructed composites of Section~\ref{sec:checks} were tested but not timed. The requirement of 32 bits of verified order, summed over the rounds, for $2^{-128}$ comes from hypothetical composites with five prime factors (Section~\ref{sec:limit}), and we could not weaken it. A4 is not a primality proof: a proof by elliptic curves costs 130 to 1270 times as much at 512 to 4096 bits (Section~\ref{sec:measure}), and A4 leaves an error probability, however small. Baillie--PSW remains cheaper. Nothing in this paper has been peer reviewed; Section~\ref{sec:checks} describes how the statements and the program were checked.

\section{Notation and basic facts}\label{sec:notation}

Throughout, $n>1$ is odd and not a perfect square, $\ell$ is its bit length (so $n\ge2^{\ell-1}$), and $n=\prod_{i=1}^{\omega}p_i^{e_i}$ with $\Omega=\sum_ie_i$. For a prime $q$ and an integer $m\neq0$, $v_q(m)$ is the exponent of $q$ in $m$, and $q^v\,\|\,m$ means $v=v_q(m)$.

\begin{itemize}[leftmargin=2em]
\item $G=(\Z/n)^*=\prod_iG_i$ with $G_i=(\Z/p_i^{e_i})^*$, cyclic of order $p_i^{e_i-1}(p_i-1)$.
\item $L=\{b\in G: b^{n-1}=1\}=\prod_iL_i$. Each $L_i$ is cyclic of order $\gcd(n-1,p_i-1)$, because $p_i\nmid n-1$.
\item $c$ is an integer with Jacobi symbol $\jac{c}{n}=-1$, and $\Rg=(\Z/n)[X]/(X^2-c)$. Conjugation $z\mapsto\bar z$ sends $X$ to $-X$, $\N(z)=z\bar z$ and $\Tr(z)=z+\bar z$. Put $\chi_i=\jac{c}{p_i}$. The ring $\Rg_i=\Rg/p_i^{e_i}$ has residue algebra $\F_{p_i^2}$ if $\chi_i=-1$ (the \emph{inert} case) and $\F_{p_i}\times\F_{p_i}$ if $\chi_i=1$ (the \emph{split} case), and $|\Rg_i^*|=p_i^{2(e_i-1)}(p_i-1)(p_i-\chi_i)$.
\item $T=\{u\in\Rg^*:u\bar u=1\}=\prod_iT_i$ is the norm-one group.
\item $H=\{z\in\Rg^*: z^n=\bar z\}=\prod_iH_i$ is the \emph{Frobenius kernel}, and $F=|H|/|\Rg^*|$.
\end{itemize}

\begin{lemma}\label{lem:H}
\textup{(a)} For $z\in H$, $z^{n^2}=\overline{z^n}=z$; the exponent of $H$ divides $n^2-1$, which is prime to every $p_i$. \textup{(b)} Reduction modulo $p_i$ is injective on $H_i$. \textup{(c)} $H_i$ is cyclic. \textup{(d)} $L\subset H$ and $\{u\in T:u^{n+1}=1\}\subset H$. \textup{(e)} For $z\in H$: $z^{n+1}=\N(z)$ and $z^{n-1}=\bar z/z$, hence $\N(z)^{n-1}=(\bar z/z)^{n+1}=z^{n^2-1}=1$. \textup{(f)} The norm $\Rg_i^*\to G_i$ is onto, and $|T_i|=p_i^{e_i-1}(p_i-\chi_i)$. \textup{(g)} The elements of $T_i$ of order prime to $p_i$ form a cyclic group of order $p_i-\chi_i$.
\end{lemma}
\begin{proof}
(a) is a computation, and (b) follows because the kernel of the reduction is a $p_i$-group. (c) In the inert case $H_i$ embeds in $\F_{p_i^2}^*$ by (b). In the split case write $z=(z_1,z_2)$ in the residue algebra; conjugation exchanges the coordinates, so $z\in H_i$ gives $z_2=z_1^n$, and $z\mapsto z_1$ embeds $H_i$ in $\F_{p_i}^*$. (d) For $b\in L$, $b^n=b=\bar b$; for $u\in T$ with $u^{n+1}=1$, $u^n=u^{-1}=\bar u$. (e) is immediate.

(f) Modulo $p_i$ the norm is $x\mapsto x^{p_i+1}$ from $\F_{p_i^2}^*$ to $\F_{p_i}^*$ in the inert case and $(s,t)\mapsto st$ in the split case; both are onto. For $k\ge1$ and $x\in\Rg_i$, $\N(1+p_i^kx)=1+p_i^k\Tr(x)+p_i^{2k}\N(x)\equiv1+p_i^k\Tr(x)\bmod p_i^{k+1}$, and the trace is onto $\Z/p_i$, since $\Tr(y/2)=y$ for $y\in\Z/p_i$. So the norm maps $(1+p_i^k\Rg_i)/(1+p_i^{k+1}\Rg_i)$ onto $(1+p_i^k\Z)/(1+p_i^{k+1}\Z)$ for every $k$, and onto the residue groups; as both filtrations are finite, it is onto. Hence $|T_i|=|\Rg_i^*|/|G_i|=p_i^{e_i-1}(p_i-\chi_i)$.

(g) The elements of order prime to $p_i$ form a subgroup of $T_i$ of order $p_i-\chi_i$, by (f). The kernel of the reduction is a $p_i$-group, so this subgroup embeds in the norm-one group of the residue algebra. That group is the kernel of the residue norm: cyclic of order $p_i+1$ in the inert case and $\{(s,s^{-1})\}$, cyclic of order $p_i-1$, in the split case. The orders agree, so the subgroup is cyclic.
\end{proof}

\section{Anchors}\label{sec:anchors}

\begin{definition}\label{def:anchor}
Let $q$ be a prime with $q^v\,\|\,n-1$ and $1\le j\le v$. An element $g\in G$ is a \emph{scalar anchor of order $q^j$} if $g^{q^j}=1$ and $\gcd(g^{q^{j-1}}-1,n)=1$. Let $q^v\,\|\,n+1$ and $1\le j\le v$. An element $g\in T$ is a \emph{torus anchor of order $q^j$} if $g^{q^j}=1$ and $\gcd(x_0-1,n)=1$, where $g^{q^{j-1}}=x_0+x_1X$. An anchor is \emph{full} if $j=v$ and \emph{of partial order} if $j<v$.
\end{definition}

\begin{lemma}\label{lem:anchor}
A scalar anchor $g$ of order $q^j$ has order exactly $q^j$ modulo every $p_i$ and modulo every $p_i^{e_i}$, and $q^j\mid p_i-1$. The $q$-Sylow subgroup $S_i$ of $L_i$ is cyclic of order $q^{v_i}$ with $j\le v_i\le v$, and the image of $\gen{g}$ in $G_i$ is the subgroup of order $q^j$ of $S_i$. In particular, for a full anchor, $S_i$ is the image of $\gen g$ for every $i$. The same holds for a torus anchor, with $p_i-\chi_i$ in place of $p_i-1$ and with the $q$-Sylow subgroup $S_i'$ of $\{u\in T_i:u^{n+1}=1\}$ in place of $S_i$.
\end{lemma}
\begin{proof}
Modulo $p_i$ the element $g^{q^{j-1}}$ is not $1$: its difference from $1$ is a unit in the scalar case, and in the torus case the first coordinate of that difference is a unit. Since $g^{q^j}=1$, the order of $g$ modulo $p_i$, and then modulo $p_i^{e_i}$, is exactly $q^j$. As $q\ne p_i$, this order divides $p_i-1$, respectively $p_i-\chi_i$ (Lemma~\ref{lem:H}(g)). The group $L_i$ is cyclic of order $\gcd(n-1,p_i-1)$ and contains the image of $g$, so its $q$-part $q^{v_i}$ has $v_i=\min(v,v_q(p_i-1))\ge j$, and a cyclic group has one subgroup of each order. In the torus case the elements $u\in T_i$ with $u^{n+1}=1$ have order prime to $p_i$, so they lie in the cyclic group of Lemma~\ref{lem:H}(g), and the argument is the same with $n+1$ and $p_i-\chi_i$.
\end{proof}

For a full anchor $g$ at $q$ and a \emph{tested level} $1\le\kappa\le v$ we put $h=g^{q^{v-\kappa}}$, of exact local order $q^\kappa$. Testing at a level below $v$ keeps the tables of the membership test small.

\section{The test}\label{sec:test}

We first describe the test with full anchors. Section~\ref{sec:refine} adds three refinements. Input: an odd integer $n\ge3$ and a target $k\ge1$.

\begin{enumerate}[leftmargin=2em]
\item \textbf{Screen.} Trial division by the primes up to a bound $B$; our program takes $B\approx(\log_2n)^2/48$, between $2^{11}$ and $2^{20}$. If a prime $p\le B$ divides $n$, the answer is ``prime'' when $n=p$ and ``composite'' otherwise; $n<B^2$ without such a divisor is prime. The same pass records the primes $q\le B$ with $q\mid n-1$ (the list $Q_-$, which always contains 2) and with $q\mid n+1$ (the list $Q_+$; it contains 2 only when $n\equiv3\bmod4$). Our program keeps at most 48 primes on each side, the smallest ones; leaving primes out only loses anchors. Perfect squares are rejected.
\item \textbf{Parameters.} Let $a$ be the least prime with $\jac an=-1$. The discriminant is $c=-1$ if $n\equiv3\bmod4$, $c=2$ if $n\equiv5\bmod8$, and $c=a$ otherwise. The fixed ring element is $z_0=t+X$ for the least $t\ge1$ ($t\ge2$ when $c=-1$) with $\jac{t^2-c}{n}=-1$. (The program searches $a<4096$ and $t<4096$; without such a $t$ it uses the scalar side only, and without such an $a$ it runs the Miller--Rabin fallback of Section~\ref{sec:fallback}.)
\item \textbf{Scalar chain} (deterministic). For $q\in Q_-$ with $q^v\,\|\,n-1$ compute $g_q=a^{(n-1)/q^v}$ and $x=g_q^{\,q^{v-1}}=a^{(n-1)/q}$; all these come from one power of $a$ and a product tree. Reject unless $a^{(n-1)/2}=-1$. For odd $q$: if $x=1$, drop $q$; otherwise keep $g_q$. Reject unless $\gcd(\prod(x-1),n)=1$, the product over the kept odd $q$.
\item \textbf{Torus chain} (deterministic, only if the plan asks for it). Let $u_0=\bar z_0/z_0\in T$. For $q\in Q_+$ with $q^v\,\|\,n+1$ compute $g'_q=u_0^{(n+1)/q^v}$ and $x=g_q'^{\,q^{v-1}}=x_0+x_1X$. If $2\in Q_+$, reject unless $u_0^{(n+1)/2}=-1$; otherwise reject unless $u_0^{\,n+1}=1$. For odd $q$: if $x=1$, drop $q$; otherwise keep $g'_q$. Reject unless $\gcd(\prod(x_0-1),n)=1$ over the kept odd $q$.
\item \textbf{Plan} (deterministic). By Definition~\ref{def:anchor} every kept $g_q$, $g'_q$ is a full anchor: $g_q^{\,q^v}=a^{n-1}=1$ by the test $a^{(n-1)/2}=-1$ (respectively $g_q'^{\,q^v}=u_0^{\,n+1}=1$), the gcd test is that of the definition, and at $q=2$ the difference from 1 is $-2$, a unit. Choose which anchors to use (the scalar anchor at 2 is always used), their tested levels $\kappa_q$ (scalar side) and $\kappa'_q$ (torus side), and the numbers $R\ge1$ of ring rounds and $r\ge0$ of scalar rounds. Let
\[
d=\prod_{q\in Q_-}q^{\kappa_q},\qquad
D=2^{\kappa^*}\cdot\prod_{\substack{q\in Q_-\\ q\text{ odd}}}q^{\kappa_q}\cdot\prod_{\substack{q\in Q_+\\ q\text{ odd}}}q^{\kappa'_q},
\]
the products over the anchors in use, where $\kappa^*=\kappa'_2$ if the torus anchor at 2 is in use and $\kappa^*=\kappa_2$ otherwise. We call $d$ the \emph{tested scalar order} and $D$ the \emph{ring credit}. The plan must have exponent $e(\ell;D,R,d,r)\ge k$ (Theorem~\ref{thm:main}). If the cheapest plan is estimated to cost more than SQFT3 with the same target, run SQFT3 instead (Section~\ref{sec:fallback}).
\item \textbf{Ring round}, $R$ times with fresh coins. Draw $z$ uniformly from $\Rg\setminus\{0\}$ until $\jac{\N(z)}{n}\ne1$; reject if the symbol is $0$. The round accepts if and only if
\begin{enumerate}[label=(\roman*)]
\item $z^n=\bar z$;
\item for every odd $q\in Q_-$ in use, $\N(z)^{(n-1)/q^{\kappa_q}}\in\gen{h_q}$;
\item $\N(z)^{(n-1)/2^{\kappa_2}}=h_2^{\,j}$ for some odd $j$;
\item for every odd $q\in Q_+$ in use, $(\bar z/z)^{(n+1)/q^{\kappa'_q}}\in\gen{h'_q}$;
\item if $2\in Q_+$ is in use, $(\bar z/z)^{(n+1)/2^{\kappa'_2}}=h_2'^{\,j}$ for some odd $j$.
\end{enumerate}
\item \textbf{Scalar round}, $r$ times with fresh coins. Draw $b$ uniformly from $[1,n-1]$. The round accepts if and only if $b^{(n-1)/q^{\kappa_q}}\in\gen{h_q}$ for every $q\in Q_-$ in use.
\item Answer ``probable prime'' if no step rejected.
\end{enumerate}

Steps 1 to 5 use no randomness: for a fixed target the anchors and the plan are functions of $n$ alone. The value $t=1$ is excluded for $c=-1$ because $\overline{(1+X)}/(1+X)=-X$ is then a fourth root of unity, which can never give an anchor of odd order. A ring round costs one exponentiation in $\Rg$: for $z\in H$ all the projections are powers of $z$, namely $\N(z)^{(n-1)/q^\kappa}=z^{(n^2-1)/q^\kappa}$ for $q\in Q_-$ and $(\bar z/z)^{(n+1)/q^{\kappa}}=z^{(n^2-1)/q^\kappa}$ for $q\in Q_+$, and the program takes them from one long power of $z$ and short powers. A scalar round costs one exponentiation modulo $n$, as a Miller--Rabin round does. With only the anchor at 2 its acceptance condition depends on the tested level and is not comparable with that of a Miller--Rabin round: for $n=3277=29\cdot113$ and $a=2$, of the 3276 bases a Miller--Rabin round accepts 294, the scalar round 196 at the full level $\kappa_2=2$ (all of them among the 294) and 392 at $\kappa_2=1$; for $n=14089$, $a=7$ and $\kappa_2=2$ the two rounds accept 198 and 144 bases, with 126 in common.

\begin{proposition}\label{prop:primes}
A prime $n$ is never rejected.
\end{proposition}
\begin{proof}
Let $n$ be prime. Then $\Rg=\F_{n^2}$, conjugation is the Frobenius map, and every nonzero $z$ satisfies $z^n=\bar z$.

\emph{Scalar chain.} $a^{(n-1)/2}=-1$ because $a$ is a non-residue. For odd $q$, $x=a^{(n-1)/q}$ is $1$ or a primitive $q$-th root of unity, and in the second case $x-1\ne0$ is a unit.

\emph{Torus chain.} $u_0=z_0^{n-1}$ lies in the cyclic group $T$ of order $n+1$, so $u_0^{n+1}=1$. Since $\N(z_0)=z_0^{n+1}$ is a non-residue, $z_0$ is not a square in $\F_{n^2}^*$, and $u_0^{(n+1)/2}=z_0^{(n^2-1)/2}=-1$. For odd $q\mid n+1$ the element $x=u_0^{(n+1)/q}$ is $1$ or has order $q$. A norm-one element $x_0+x_1X$ with $x_0=1$ has $cx_1^2=0$, so $x_1=0$; hence $x\ne1$ implies that $x_0-1\ne0$ is a unit.

\emph{Ring round.} The sampled $z$ is a unit whose norm is a non-residue. $\N(z)^{(n-1)/q^\kappa}$ lies in the unique subgroup of order $q^\kappa$ of $\F_n^*$, which is $\gen{h_q}$. For $q=2$ it has order exactly $2^{\kappa}$, since $\N(z)^{(n-1)/2}=-1$, so it is an odd power of $h_2$. The torus conditions hold in the same way in the cyclic group $T$; for $q=2$, $(\bar z/z)^{(n+1)/2}=z^{(n^2-1)/2}=-1$ gives the odd power.

\emph{Scalar round.} $b^{(n-1)/q^\kappa}$ lies in the unique subgroup of order $q^\kappa$ of $\F_n^*$.
\end{proof}

\section{The error bound}\label{sec:bound}

From now on $n$ is composite, odd and not a square, and has reached the random rounds, so that all kept elements are anchors.

\begin{lemma}[scalar round]\label{lem:scalar}
For uniform $b\in[1,n-1]$,
\[\Pr[\text{the round accepts}]=d^{\,1-\omega}\,\frac{|L|}{n-1}\le d^{\,1-\Omega}.\]
\end{lemma}
\begin{proof}
The anchor at 2 is always in use, and acceptance at one $q$ gives $b^{n-1}=1$; so accepted bases lie in $L=\prod_iL_i$. Fix $q$ and write $n-1=q^vw$ with $q\nmid w$. On the cyclic group $L_i$ the map $b\mapsto b^w$ is onto the $q$-Sylow subgroup, which has order exactly $q^v$ by Lemma~\ref{lem:anchor}, and raising to the power $q^{v-\kappa}$ maps that onto its subgroup of order $q^\kappa$, the local image of $\gen{h_q}$. So $\pi_q\colon b\mapsto b^{(n-1)/q^\kappa}$ is a surjective homomorphism from $L_i$ to the local image of $\gen{h_q}$. For distinct primes the targets have coprime orders and $L_i$ is cyclic, so the product of the $\pi_q$ is onto. For $b$ uniform in $L$ the family of the local values $\pi_q(b)\bmod p_i^{e_i}$, over all $q$ and $i$, is therefore uniform on the product of the targets. The round accepts if and only if, for each $q$, the $\omega$ local values are those of one element $h_q^{\,j}$: these are $q^\kappa$ tuples out of $q^{\kappa\omega}$. This gives the equality.

For the inequality, $|L|\le\prod_i(p_i-1)$ and $\varphi(n)\le n-1$ give $|L|/(n-1)\le\prod_ip_i^{1-e_i}$. Each $q^{\kappa_q}$ divides $p_i-1$, so $d\mid p_i-1$ and $p_i>d$. Hence $|L|/(n-1)\le d^{\,\omega-\Omega}$.
\end{proof}

\begin{lemma}[ring round]\label{lem:ring}
\[\Pr[\text{the round accepts}]\le F\cdot D^{\,1-\omega}\qquad\text{and}\qquad\Pr[\text{the round accepts}]\le D^{\,1-\Omega}.\]
\end{lemma}
\begin{proof}
An accepted $z$ has unit norm and satisfies (i), so $z\in H$. On each cyclic group $H_i$ consider the homomorphisms
\[\psi_q(z)=\N(z)^{(n-1)/q^{\kappa_q}}=z^{(n^2-1)/q^{\kappa_q}},\qquad\psi'_q(z)=(\bar z/z)^{(n+1)/q^{\kappa'_q}}=z^{(n^2-1)/q^{\kappa'_q}}.\]
By Lemma~\ref{lem:H}(e) their values lie in $L_i$, respectively in $\{u\in T_i:u^{n+1}=1\}$, and are killed by $q^{\kappa}$; by Lemma~\ref{lem:anchor} they lie in the local images of $\gen{h_q}$ and $\gen{h'_q}$, which are cyclic of order $q^\kappa$.

\emph{Odd $q$.} Restricted to the scalars $L_i\subset H_i$, $\psi_q(b)=(b^2)^{(n-1)/q^{\kappa}}$, which is onto the image of $\gen{h_q}$ by the proof of Lemma~\ref{lem:scalar}, because squaring is a bijection on a group of odd order. Restricted to $\{u\in T_i:u^{n+1}=1\}\subset H_i$, $\psi'_q(u)=(u^{-2})^{(n+1)/q^{\kappa'}}$, onto the image of $\gen{h'_q}$ for the same reason. So these maps are onto on every $H_i$.

\emph{The prime 2.} Let $\psi_2$ be the map of condition (iii), or of condition (v) when $2\in Q_+$ is in use, with values in the cyclic group $C_i$ of order $2^{\kappa^*}$ generated locally by $h_2$, respectively $h'_2$. If no $z\in H$ satisfies that condition, the round never accepts. Otherwise some $z\in H$ has $\psi_2(z)=h_2^{\,j}$, respectively $h_2'^{\,j}$, with $j$ odd, an element of order $2^{\kappa^*}$ in every $C_i$, so $\psi_2(H_i)=C_i$ for all $i$.

The maps for distinct primes have targets of coprime orders and $H_i$ is cyclic, so their product is onto. For $z$ uniform in $H$ the labels are uniform on the product of the targets over all primes $q$ and all $i$. The accepted label tuples are, for each odd $q$, the $q^\kappa$ diagonal ones out of $q^{\kappa\omega}$, and for $2$ the $2^{\kappa^*-1}$ diagonal ones with odd exponent out of $2^{\kappa^*\omega}$. (When $2\in Q_+$ is in use, condition (iii) is a further restriction, which the count ignores.) Hence at most $\tfrac12|H|D^{1-\omega}$ elements are accepted.

The sample is uniform on a set that contains the units $z$ with $\jac{\N(z)}{n}=-1$. The character $z\mapsto\jac{\N(z)}{n}$ of $\Rg^*$ is nontrivial: some $e_i$ is odd because $n$ is not a square, the local norm $\Rg_i^*\to G_i$ is onto by Lemma~\ref{lem:H}(f), and a $z$ whose norm is a non-residue at $p_i$ and $1$ at the other primes has $\jac{\N(z)}{n}=(-1)^{e_i}=-1$. So the sample set has at least $|\Rg^*|/2$ elements, and
\[\Pr[\text{accept}]\le\frac{\tfrac12|H|D^{1-\omega}}{\tfrac12|\Rg^*|}=F\,D^{1-\omega}.\]

For the second bound, $|H_i|\le|(\Rg_i/p_i)^*|$ by Lemma~\ref{lem:H}(b), so $|H_i|/|\Rg_i^*|\le p_i^{-2(e_i-1)}$. Next, $D<p_i^2$ for every $i$. Write $D=S_-S_+2^{\kappa^*}$ with $S_-$ the odd part of $d$ and $S_+$ the odd part of $\prod q^{\kappa'_q}$. By Lemma~\ref{lem:anchor}, $S_-\mid p_i-1$ and $S_+\mid p_i-\chi_i$; they are coprime because one divides $n-1$ and the other $n+1$; and $2^{\kappa^*}$ divides $p_i-1$ if it comes from the scalar side and $p_i-\chi_i$ if it comes from the torus side. If $\chi_i=-1$ the scalar factors divide $p_i-1$ and the torus factors divide $p_i+1$, so $D\mid p_i^2-1$. If $\chi_i=1$ all three factors divide $p_i-1$ and are pairwise coprime, so $D\mid p_i-1$. Thus $F\le\prod_ip_i^{-2(e_i-1)}\le D^{-(\Omega-\omega)}$ and $F\,D^{1-\omega}\le D^{1-\Omega}$.
\end{proof}

\begin{remark}\label{rem:exact}
The count in this proof is exact. If $v_2(|H_i|)=v_2(n^2-1)$ for every $i$, then exactly $\tfrac12|H|D^{1-\omega}$ elements are accepted, all of them units with $\jac{\N(z)}{n}=-1$; otherwise none is. So the first bound is attained on the units of non-residue norm; over the sample set $S$ of the program, of size $n^2-1-\tfrac12|\Rg^*|$, whose non-units are drawn and rejected, the probability of acceptance is smaller by the factor $\tfrac12|\Rg^*|/|S|$.
\end{remark}
\begin{proof}
For $z\in H_i$ the element $z^{(n^2-1)/2^{\kappa^*}}$ has order $2^{\kappa^*}$ only if $v_2(\ord z)=v_2(n^2-1)$, so if some $v_2(|H_i|)<v_2(n^2-1)$ the condition at 2 fails everywhere. Otherwise $\psi_2$ is onto, and two facts make the count exact. (a) If $2\in Q_+$ is in use, then $n\equiv3\bmod4$, $\kappa_2=1$ and $h_2=-1$, and raising (v) to the power $2^{\kappa'_2-1}$ gives $\N(z)^{(n-1)/2}=z^{(n^2-1)/2}=-1$, which is (iii); so (iii) is no further restriction. (b) An accepted $z$ has $\N(z)^{(n-1)/2}=-1$, so the order of $\N(z)$ modulo $p_i$ has 2-adic valuation $v_2(n-1)$, and $\jac{\N(z)}{p_i}=-1$ exactly when $v_2(p_i-1)=v_2(n-1)$. The local sizes $|H_i|$ quoted after Lemma~\ref{lem:DF} show that the hypothesis forces $n\equiv p_i\bmod2^{v_2(n^2-1)}$, hence $v_2(p_i-1)=v_2(n-1)$, for inert $p_i$, and $v_2(p_i-1)\ge v_2(n^2-1)>v_2(n-1)$ for split $p_i$. Hence $\jac{\N(z)}{n}=\prod_{\chi_i=-1}(-1)^{e_i}=\jac cn=-1$.
\end{proof}

The factor $F$ is small for composites with few prime factors. We use the following estimate without proof.

\begin{lemma}[Damg{\aa}rd and Frandsen~\cite{DF03,DF06}]\label{lem:DF}
For odd composite non-square $n$ and $\jac cn=-1$:
\begin{center}
\begin{tabular}{ccl@{\qquad\qquad}ccl}
\toprule
$\Omega$ & $\omega$ & bound on $F$ & $\Omega$ & $\omega$ & bound on $F$\\
\midrule
2 & 2 & $2n^{-2/3}$ & 4 & 2 & $2n^{-10/9}$\\
3 & 1 & $n^{-4/3}$ & 4 & 3 & $2n^{-2/3}$\\
3 & 2 & $n^{-2/3}$ & 4 & 4 & $2n^{-2/15}$\\
3 & 3 & $2n^{-2/5}$ &&&\\
\bottomrule
\end{tabular}
\end{center}
\end{lemma}

This is Lemma~36 of the report~\cite{DF03} and Lemma~22 of the journal version~\cite{DF06}. The local sizes behind it are $|H_i|=\gcd(n-p_i,\,p_i^2-1)$ in the inert case and $|H_i|=\gcd(n^2-1,\,p_i-1)$ in the split case. Since $F$ depends on $c$ only through the signs $\chi_i$, we evaluated it from these sizes for every $n<4\cdot10^5$ with $\Omega\le4$ and every sign vector $(\chi_i)$ with $\prod_i\chi_i^{e_i}=-1$ (491\,784 pairs) and found no violation of the table.

\begin{theorem}\label{thm:main}
Let a composite $n$ of bit length $\ell$ reach the random rounds with ring credit $D$, tested scalar order $d$, and a plan of $R$ ring rounds and $r$ scalar rounds, all coins independent and uniform (the samples of steps 6 and 7 uniform on their sets). Then $\Pr[\text{probable prime}]\le2^{-e}$ with
\[
e(\ell;D,R,d,r)=\min\Bigl(\min_{(\Omega,\omega)}\bigl[R\,\delta_{\Omega,\omega}+R(\omega-1)\log_2D+r(\Omega-1)\log_2d\bigr],\ \ 4R\log_2D+4r\log_2d\Bigr),
\]
where the inner minimum runs over the seven rows of Lemma~\ref{lem:DF} and $\delta_{\Omega,\omega}=\max(0,\lfloor\alpha(\ell-1)\rfloor-\tau)$ for the row $F\le2^{\tau}n^{-\alpha}$.
\end{theorem}
\begin{proof}
The plan is a function of $n$, so the rounds are independent trials with the acceptance probabilities of Lemmas~\ref{lem:scalar} and~\ref{lem:ring}. If $\Omega\le4$, then $n$ belongs to one row of the table ($\Omega=\omega=1$ is prime, and powers of one prime with even exponent are squares). A ring round accepts with probability at most $\min(1,2^\tau n^{-\alpha})D^{1-\omega}\le2^{-\delta}D^{1-\omega}$ and a scalar round with probability at most $d^{1-\Omega}$. If $\Omega\ge5$, a ring round accepts with probability at most $D^{1-\Omega}\le D^{-4}$ and a scalar round with probability at most $d^{-4}$.
\end{proof}

The program evaluates $e$ with integer arithmetic: it computes $D^{R(\omega-1)}d^{\,r(\Omega-1)}$ and $D^{4R}d^{4r}$ exactly and takes $\lfloor\log_2\rfloor$ of them, so every rounding is downwards.

\subsection{What limits the exponent}\label{sec:limit}

The weakest row of Lemma~\ref{lem:DF} is $\Omega=\omega=4$, with $\delta=\lfloor2(\ell-1)/15\rfloor-1$: 67 bits at 512 bits, 135 at 1024 bits and 271 at 2048 bits. So from $\ell\ge969$ (for $k=128$) or $\ell\ge1929$ (for $k=256$) one ring round settles all composites with $\Omega\le4$, and only the last term matters:
\[R\log_2D+r\log_2d\ \ge\ k/4 .\]
For $k=128$ this asks for 32 bits of verified order, summed over the rounds. The coefficient 4 is the smallest value of $\Omega-1$ for $\Omega\ge5$, and the present estimates give no stronger uniform coefficient. Consider a squarefree product $n$ of five primes, all inert for $c$, with $p^2-1\mid n-p$ for each of them. Its Frobenius kernel is the whole unit group, $F=1$, and by Remark~\ref{rem:exact} (the 2-parts agree automatically, since $n\equiv p\bmod p^2-1$) a ring round with full anchors accepts exactly $\tfrac12|\Rg^*|D^{-4}$ elements, all units of non-residue norm. With $U=|\Rg^*|$ the probability of acceptance is therefore $D^{-4}$ on those units and $D^{-4}\,U/(2(n^2-1)-U)$ over the sample set of the program; the bound $D^{-4}$ cannot be improved beyond this factor, which is close to 1. These divisibilities imply that $p-1\mid n-1$ and $p+1\mid n+1$ for every prime $p\mid n$; the converse fails, for the two conditions give only $(p^2-1)/2\mid n-p$ (for example $p=5$, $n=65$). The number $k$ of prime factors of such an $n$ is odd, since $\jac cn=(-1)^k=-1$ when all of them are inert, and Williams~\cite[p.~142]{Williams77} showed that the conditions $p-1\mid n-1$ and $p+1\mid n+1$ for all $p\mid n$ exclude $k=3$; so five is the smallest case that is not excluded. (His theorem concerns Carmichael numbers with a Lucas property for a discriminant $\Delta$ with $\jac\Delta n=-1$, which forces all prime factors to be inert for $\Delta$; here that is an assumption.) No such number is known~\cite{Williams77,MD15}. The same obstruction limits the tests of~\cite{DF06,Seysen05} to $24^{-4}$ per round, and Grantham~\cite{Grantham98} already names composites with five prime factors as the case that needs a better analysis. As long as it stands, a proven bound of $2^{-128}$ needs 32 bits of anchored order, however the rounds are arranged.

\subsection{Inputs with small anchors}\label{sec:fallback}

When $n^2-1$ has few small prime factors, the plan needs many rounds. If its estimated cost exceeds that of SQFT3 at the same target, the program runs SQFT3 with $t=\lceil(k+4)/\log_2331776\rceil$ rounds and reports $e=\lfloor t\log_2331776-4\rfloor$, from Seysen's bound $16/331776^{t}$~\cite[Proposition~20]{Seysen05}, which we use without proof; its hypothesis, no prime factor below 200, is ensured by trial division. If no prime below 4096 has Jacobi symbol $-1$ (or, with trial division switched off for tests, $n\le200$), it runs $\lceil k/2\rceil$ rounds of Miller--Rabin and reports $e=2\lceil k/2\rceil$. The hand-over is decided twice: before any chain, from an estimate in which every listed prime gives an anchor, and after the chains, from the anchors that were verified. These decisions rest on the cost model, not on measured times. An input that is handed over after the chains has paid for trial division and for one or two fixed chains as well as for SQFT3; on such inputs A4 costs more than SQFT3, and its gain is on the inputs that have anchors.

\section{Three refinements}\label{sec:refine}

Each refinement changes an acceptance condition and gives a round more credit. They adapt ideas of~\cite{BB00,DF06,Seysen05} to anchors from fixed elements on both sides of $n$. The first two were found by enumerating what the test of Section~\ref{sec:test} leaves unused; the third lets the first random round supply an anchor that the fixed base did not give.

\subsection{Anchors of partial order}\label{sec:partial}

In step 3, when $x=a^{(n-1)/q}=1$, the prime $q$ gives no full anchor, but $g_q=a^{(n-1)/q^v}$ may still be nontrivial. Let $j\ge0$ be least with $g_q^{\,q^j}=1$. If $j\ge1$ and $\gcd(g_q^{\,q^{j-1}}-1,n)=1$, then $g_q$ is an anchor of order $q^j$ (Definition~\ref{def:anchor}); the gcd is taken together with the others. For a prime $n$ this happens when the fixed base is a $q^{v-j}$-th power but not a $q^{v-j+1}$-th power. By Lemma~\ref{lem:anchor} the Sylow subgroups $S_i$ may now be larger than the image of $\gen g$, and of different sizes for different $i$, so membership in $\gen g$ cannot be required of a projection. Instead we use the following condition. For the scalar round a condition of this kind, with its count, is in~\cite[Definition~2.1, Lemma~2.8, Proposition~2.9]{BB00}; Lemmas~\ref{lem:C} and~\ref{lem:partial} give the count in the form we need and extend it to the ring round and to torus anchors.

\begin{definition}[lifted condition]\label{def:lift}
Let $g$ be an anchor of order $q^j$ and let $y$ satisfy $y^{q^v}=1$. Let $\lambda\ge0$ be least with $y^{q^{j+\lambda}}=1$. The lifted condition holds if $y^{q^\lambda}\in\gen g$.
\end{definition}
The condition is applied to $y=b^{(n-1)/q^v}$ in a scalar round and to $y=\N(z)^{(n-1)/q^v}$, respectively $y=(\bar z/z)^{(n+1)/q^v}$, in a ring round; an element with $y^{q^v}\ne1$ is rejected. For $\lambda\ge1$ the element $y^{q^\lambda}$ is then a generator of $\gen g$, because $(y^{q^\lambda})^{q^{j-1}}=y^{q^{j+\lambda-1}}\ne1$.

\emph{Primes pass.} For prime $n$ the $q$-Sylow subgroup $S$ of $\F_n^*$, or of $T$, is cyclic of order $q^v$ and $\gen g$ is its subgroup of order $q^j$. If $y\in S$ has order $q^m$ with $m\le j$, then $\lambda=0$ and $y\in\gen g$. If $m>j$, then $\lambda=m-j$ and $y^{q^\lambda}$ has order $q^j$, so it lies in $\gen g$.

\begin{lemma}[count]\label{lem:C}
Let $S=\prod_{i=1}^{\omega}S_i$ with $S_i$ cyclic of order $q^{v_i}$, $1\le j\le v_i\le v$, put $v_{\min}=\min_iv_i$, and let $\Gamma\subset S$ be cyclic of order $q^j$ with injective projection to every $S_i$. The number of $y\in S$ that satisfy the lifted condition for $\Gamma$ is
\[A=q^j+\varphi(q^j)\sum_{\lambda=1}^{v_{\min}-j}q^{\omega\lambda},\qquad\text{and}\qquad\frac{A}{|S|}\le q^{\,j(1-\omega)}.\]
\end{lemma}
\begin{proof}
For $\lambda=0$ all coordinates satisfy $y_i^{q^j}=1$ and $y\in\Gamma$: these are $q^j$ elements. For $\lambda\ge1$, $y^{q^\lambda}=\gamma$ for a generator $\gamma$ of $\Gamma$. Each coordinate $\gamma_i$ has order $q^j$, so $y_i$ has order exactly $q^{j+\lambda}$; this needs $v_i\ge j+\lambda$ for all $i$, that is $\lambda\le v_{\min}-j$, and then $\lambda$ is indeed the least exponent. In the cyclic group $S_i$ the $q^\lambda$-th powers form the subgroup of order $q^{v_i-\lambda}\ge q^j$, which contains $\gamma_i$, so $y_i^{q^\lambda}=\gamma_i$ has exactly $q^\lambda$ solutions. That gives $q^{\omega\lambda}$ elements for each of the $\varphi(q^j)$ generators and each $\lambda$. For the inequality, $|S|\ge q^{\omega v_{\min}}$. With $Y=q^{\omega(v_{\min}-j)}\ge1$, summing the geometric series,
\[A=q^j\Bigl(1+\frac{(q-1)q^{\omega-1}}{q^\omega-1}(Y-1)\Bigr)\le q^jY,\]
because $(q-1)q^{\omega-1}=q^\omega-q^{\omega-1}\le q^\omega-1$. Hence $A/|S|\le q^jY/q^{\omega v_{\min}}=q^{j(1-\omega)}$.
\end{proof}

For $v_1=\dots=v_\omega=j$ the fraction is $q^{j(1-\omega)}$ exactly, the value of a full anchor.

\begin{lemma}\label{lem:partial}
Let the anchors in use be full anchors at tested levels and anchors of partial order $q^{j_q}$ tested by the lifted condition, and let $q^{j_q}$ be the contribution of such an anchor to $d$ and $D$. Then the bounds of Lemmas~\ref{lem:scalar} and~\ref{lem:ring} hold (in Lemma~\ref{lem:scalar}, with $\le$ in place of the equality).
\end{lemma}
\begin{proof}
\emph{Scalar round.} Accepted bases lie in $L$ as before. Since $L_i$ is cyclic, for $b$ uniform in $L$ the projections $b^{(n-1)/q^v}$ to the Sylow subgroups $\prod_iS_i$ are uniform, and independent over the primes $q$. For an anchor of partial order, Lemma~\ref{lem:anchor} gives the hypotheses of Lemma~\ref{lem:C} with $\Gamma=\gen g$, so the accepted fraction at $q$ is at most $q^{j(1-\omega)}$. The second inequality is as before, since $d\mid p_i-1$ for every $i$.

\emph{Ring round.} For $z\in H$, Lemma~\ref{lem:H}(e) shows that $y=\N(z)^{(n-1)/q^v}$ lies in $S_i$ locally and $y'=(\bar z/z)^{(n+1)/q^v}$ in $S_i'$. Restricted to $L_i$ the first map is $b\mapsto(b^2)^{(n-1)/q^v}$, onto $S_i$ because $q$ is odd; restricted to $\{u\in T_i:u^{n+1}=1\}$ the second is $u\mapsto(u^{-2})^{(n+1)/q^v}$, onto $S_i'$. So both are onto on the cyclic group $H_i$, and for $z$ uniform in $H$ the values are uniform on $\prod_iS_i$ and $\prod_iS_i'$, independently of the labels at the other primes. Lemma~\ref{lem:C} bounds the accepted fraction by $q^{j(1-\omega)}$. For the second bound of Lemma~\ref{lem:ring}, $q^{j}\mid p_i-1$, respectively $p_i-\chi_i$, is all that its proof uses.
\end{proof}

The anchors at 2 are never of partial order: both chains require $g_2^{\,2^{v-1}}=-1$.

\subsection{The full 2-part of $n^2-1$ for $n\equiv1\bmod4$}\label{sec:dyadic}

Let $n\equiv1\bmod4$ and $n-1=2^s\mu$ with $\mu$ odd, so that $v_2(n^2-1)=s+1$. With the parameters of step 2, $c=a$ (for $n\equiv5\bmod8$ both are 2), hence $X^2=a$. The scalar anchor at 2 is $g=a^{\mu}$ with $g^{2^{s-1}}=-1$; this needs the scalar chain with base $a$ (Section~\ref{sec:impl} describes an option whose scalar chain has another base). Assume that 2 is tested at its full level $\kappa_2=s$. Since $2\notin Q_+$, the only condition at the prime 2 is (iii), and it sees only $2^s$ of the 2-part $2^{s+1}$ of $n^2-1$. The missing factor is available:
\[\Gamma_0=a^{(\mu-1)/2}X\in\Rg\qquad\text{satisfies}\qquad\Gamma_0^2=a^{\mu-1}X^2=g,\quad\Gamma_0^{\,2^s}=-1 .\]
So $\Gamma_0$ has order exactly $2^{s+1}$ in $\Rg$ and in every $\Rg_i$, and its odd powers are the coset $\Gamma_0\gen g$. Moreover $\Gamma_0\in H$: with $\eta=a^{(\mu-1)/2}$ we have $\Gamma_0^{\,n}=\eta^n(X^2)^{(n-1)/2}X=\eta^na^{(n-1)/2}X=-\eta X=\overline{\Gamma_0}$, because $a^{(n-1)/2}=-1$ and $\eta^{n-1}=(a^{(n-1)/2})^{\mu-1}=1$.

\begin{definition}[condition (iii$^+$)]
$z^{(n^2-1)/2^{s+1}}=\Gamma_0^{\,j}$ for some odd $j$.
\end{definition}
For $z\in H$ it implies condition (iii): $\N(z)^{(n-1)/2^s}=z^{(n^2-1)/2^s}=\Gamma_0^{2j}=g^{\,j}$.

\emph{Primes pass.} For prime $n$ and $z$ of non-residue norm, $z^{(n^2-1)/2}=\N(z)^{(n-1)/2}=-1$, so $z$ is a non-square in the cyclic group $\F_{n^2}^*$ and $z^{(n^2-1)/2^{s+1}}$ has order exactly $2^{s+1}$. The elements of that order are the odd powers of any one of them, and $\Gamma_0$ is one.

\begin{lemma}\label{lem:dyadic}
If condition \textup{(iii$^+$)} is added to the ring round, both bounds of Lemma~\ref{lem:ring} hold with $2^{s+1}$ in place of $2^{\kappa^*}$ in $D$; so do the bounds of Lemma~\ref{lem:partial} when some odd primes carry anchors of partial order.
\end{lemma}
\begin{proof}
Put $M=(n^2-1)/2^{s+1}$, an odd integer, and let $P_i$ be the 2-Sylow subgroup of the cyclic group $H_i$, of order $2^{\beta_i}$. The exponent of $H_i$ divides $n^2-1$, so $\beta_i\le s+1$ and the odd part of $|H_i|$ divides $M$. Hence $z\mapsto z^M$ maps $H_i$ onto $P_i$. Since $\Gamma_0\in H$ has order $2^{s+1}$ in every $\Rg_i$, $\beta_i=s+1$ and $P_i$ is generated by the image of $\Gamma_0$, for every $i$. For $z$ uniform in $H$ the tuple of the local values of $z^M$ is uniform on $\prod_iP_i$, of order $2^{(s+1)\omega}$, and independent of the labels at the odd primes: $z^M$ depends only on the 2-primary component of $H_i$, and every odd label, lifted or not, only on its odd component. The accepted tuples are the $2^s$ diagonal ones with odd exponent. The fraction $2^s/2^{(s+1)\omega}=\tfrac12(2^{s+1})^{1-\omega}$ replaces the factor $\tfrac12(2^{\kappa^*})^{1-\omega}$ in the proof of Lemma~\ref{lem:ring}, and the accepted fraction is its product with the fractions at the odd primes, of Lemma~\ref{lem:ring} or Lemma~\ref{lem:C}; the rest of the proof of Lemma~\ref{lem:ring} gives $F\,D^{1-\omega}$.

For the second bound it remains to see that $D\mid p_i^2-1$ or $D\mid p_i-1$. Now $2^{s+1}$ divides $|H_i|$, which divides $p_i-1$ in the split case and $p_i^2-1$ in the inert case, by the embeddings of Lemma~\ref{lem:H}(c). The odd factors of $D$ from the scalar side divide $p_i-1$, those from the torus side divide $p_i-\chi_i$, and the three parts are pairwise coprime.
\end{proof}

The gain is one bit of ring credit, that is up to four bits of exponent per ring round (four in the term for $\Omega\ge5$, $\omega-1$ in the rows of Lemma~\ref{lem:DF}). With full anchors at the odd primes the count is exact, as in Remark~\ref{rem:exact}: exactly $\tfrac12|H|D^{1-\omega}$ elements are accepted, all of non-residue norm (for instance $\Gamma_0$ itself when all odd anchors are on the scalar side, since its norm $-g$ has Jacobi symbol $-1$). So, as in Remark~\ref{rem:exact}, the first bound is attained on the units of non-residue norm, and over the sample set of the program up to the factor $\tfrac12|\Rg^*|/(n^2-1-\tfrac12|\Rg^*|)$.

Our program uses (iii$^+$) only when no torus anchor is in use. The round then has the following form, and the test costs no further exponentiation. Let $\Delta=2^sf$ be the product of the prime powers by which the scalar projections are separated ($f$ odd), $E=(n-1)/\Delta$ and $W=z^{(E-1)/2}$, the long power of the round. Then $Y_1=W^2z=z^{(n-1)/\Delta}$, $Y_2=Y_1^{\Delta/2}=z^{(n-1)/2}$, the Frobenius condition is $Y_2^2z=\bar z$, and with $U=Y_2z=z^{(n+1)/2}$ and the scalar $\xi=\N(W)^f\,\N(z)^{(f-1)/2}$ one has, for $z\in H$,
\[\xi\,U=z^{\frac{n+1}2\left(f(E-1)+(f-1)+1\right)}=z^{\frac{n+1}2fE}=z^{M}.\]
So (iii$^+$) holds if and only if $U=yX$ with $y\in\Z/n$ and $\xi\,y\,a^{-(\mu-1)/2}\in\gen g$, which the program tests after the Frobenius condition has passed.

\subsection{One more scalar anchor from the first ring round}\label{sec:learn}

Let the plan have $R\ge1$ ring rounds and $r\ge1$ scalar rounds, and let $q$ be a small odd prime with $q\,\|\,n-1$ at which the fixed base gave no anchor. The first ring round, with witness $z$, also computes $\gamma=\N(z)^{(n-1)/q}$. After that round has accepted:
\begin{itemize}[leftmargin=2em]
\item if $\gamma=1$, the plan continues unchanged: $r$ scalar rounds with tested order $d$;
\item if $\gamma\ne1$ and ($\gamma^q\ne1$ or $\gcd(\gamma-1,n)\ne1$), the answer is ``composite'';
\item otherwise $\gamma$ is a full anchor at $q$ (Lemma~\ref{lem:anchor} with $v=1$), the scalar rounds test the order $dq$, and there are $r'\le r$ of them, the least number with $e(\ell;D,R,dq,r')\ge k$.
\end{itemize}
The printed exponent is $\min(e',e'')$ with $e'=e(\ell;D,R,d,r)$ and $e''=e(\ell;D,R,dq,r')$. For a prime $n$, $\gamma^q=\N(z)^{n-1}=1$ and $\gamma\ne1$ makes $\gamma-1$ a unit; the scalar rounds with the new anchor accept every base, since $b^{(n-1)/q}$ lies in the subgroup of order $q$ of $\F_n^*$, which is $\gen\gamma$. So primes pass, and a prime learns the root with probability $1-1/q$. Obtaining a root from a first random element is discussed in~\cite[Section~3]{BB00} and used in~\cite{DF06,Seysen05}; here it supplements the anchors from the fixed elements.

\begin{proposition}\label{prop:learn}
For composite $n$, $\Pr[\text{probable prime}]\le2^{-\min(e',e'')}$.
\end{proposition}
\begin{proof}
Fix the row of Theorem~\ref{thm:main} to which $n$ belongs ($\Omega\ge5$ counts as one row). Let $\rho$ be the bound of that row for one ring round, with the credits of Lemma~\ref{lem:partial}, and $\sigma_0$, $\sigma_1$ its bounds for one scalar round with tested order $d$ and $dq$, by Lemmas~\ref{lem:scalar} and~\ref{lem:partial} for the anchor set of that case. Let $Z_1$ be the first ring witness. Whether the first round accepts, and which of the three cases occurs, is a function of $Z_1$. Conditionally on $Z_1$ the other $R-1$ ring rounds and the scalar rounds use fresh independent coins. Hence
\[\Pr[\text{probable prime}]\le\Pr[\text{first round accepts}]\cdot\rho^{R-1}\cdot\max(\sigma_0^{\,r},\sigma_1^{\,r'})\le\rho^{R}\max(\sigma_0^{\,r},\sigma_1^{\,r'}).\]
With the roundings of Theorem~\ref{thm:main}, $-\log_2$ of $\rho^R\sigma_0^r$ and of $\rho^R\sigma_1^{r'}$ is at least the term of that row in $e'$ and in $e''$, respectively, and these are at least $e'$ and $e''$.
\end{proof}

The ring credit $D$ is not changed by learning: the first round has no anchor at $q$, and later ring rounds are not given one. Our program uses this step for $q\le47$, when no torus anchor and no condition (iii$^+$) is in use, and chooses the prime that maximizes $(r-r')(1-1/q)$.

\begin{theorem}\label{thm:refined}
Let a composite $n$ reach the random rounds of the test with the refinements of this section, where the step of Section~\ref{sec:learn} is used only when no torus anchor and no condition (iii$^+$) is in use. Then $\Pr[\text{probable prime}]\le2^{-e}$ for the printed exponent $e$, which is $e(\ell;D,R,d,r)$ of Theorem~\ref{thm:main} with the credits of Lemmas~\ref{lem:partial} and~\ref{lem:dyadic}, or the minimum of Proposition~\ref{prop:learn}.
\end{theorem}
\begin{proof}
The anchors, the credits and $(R,r)$ are functions of $n$, except for the branch of Section~\ref{sec:learn}, which Proposition~\ref{prop:learn} treats. Lemmas~\ref{lem:partial} and~\ref{lem:dyadic} replace Lemmas~\ref{lem:scalar} and~\ref{lem:ring} in the proof of Theorem~\ref{thm:main}; Lemma~\ref{lem:dyadic} covers its combination with anchors of partial order, and by hypothesis Section~\ref{sec:learn} is not combined with Section~\ref{sec:dyadic}.
\end{proof}

\begin{theorem}[the whole test]\label{thm:whole}
Let $n\ge3$ be odd and $k\ge1$, and run the program with its default options. If $n$ is prime, the answer is ``prime'' or ``probable prime''. If $n$ is composite, the answer is never ``prime'', and it is ``probable prime'' with probability at most $2^{-e}$ for the printed exponent $e\ge k$, where in the branch that runs SQFT3 we rely on Seysen's bound.
\end{theorem}
\begin{proof}
The answer ``prime'' is given only by trial division, when $n$ is one of the primes up to $B$ or $n<B^2$ has no prime factor up to $B$; both are proofs. A prime passes every check: Proposition~\ref{prop:primes}, the paragraphs on primes in Sections~\ref{sec:partial} to~\ref{sec:learn}, and in the fallbacks the fact that SQFT3 and Miller--Rabin never reject a prime. For a composite that reaches the anchored rounds, Theorem~\ref{thm:refined} gives the bound. In the fallbacks of Section~\ref{sec:fallback} the preceding steps use no coins, so the rounds of SQFT3 or of Miller--Rabin are independent of them, and the printed exponent is that of Seysen's Proposition~20, whose hypothesis is ensured by trial division, or $2\lceil k/2\rceil$ from the bound $1/4$ per Miller--Rabin round.
\end{proof}

\section{Implementation}\label{sec:impl}

The program \texttt{a4v2} is 2815 lines of C on GMP's \texttt{mpn} layer, with a scalar Montgomery kernel on 64-bit limbs that it shares with our reference implementations of Miller--Rabin and SQFT3.

\paragraph{Order of work.} The scalar chain is run first, and its first value is $a^{(n-1)/2}$, which must be $-1$. A composite without small factors for which $a^{(n-1)/2}\ne-1$, as for almost every product of two random primes, is therefore rejected after about one modular exponentiation, whatever the plan would have been. Whether to buy the torus chain is decided afterwards, with the anchors that the scalar chain gave. An option for inputs that are expected to be prime starts instead with one power of $z_0$ in $\Rg$ that yields both chains at once (the scalar chain then has base $\N(z_0)$); from 2048 bits on it accepts primes up to 4 percent faster, and it rejects composites more slowly (about 1.3 Miller--Rabin rounds).

\paragraph{Fixed chains.} The exponent of a chain is divided only by the tested power $q^\kappa\le2^{20}$ of each listed prime ($2^{16}$ for $q=2$), so that $h_q=a^{(n-1)/q^\kappa}$ is obtained directly and all prime powers in the product tree are small. The element $g_q$ is an anchor exactly when $h_q^{\,q^{\kappa-1}}=a^{(n-1)/q}$ passes the gcd test, although $g_q$ itself is not computed when $\kappa<v$; anchors of partial order need $g_q$ and are used only when $\kappa=v$. One terminal test per chain suffices: $a^{(n-1)/2}=-1$ implies $a^{n-1}=1$, which is the value of every $g_q^{\,q^v}$. The membership test in $\gen h$, $h$ of order $q^\kappa$, finds the digits of the exponent in base $q$ one by one from tables of the powers of $h^{q^{\kappa-1}}$ (a baby-step table for larger $q$).

\paragraph{The torus chain as a ladder on traces.} Let $\nu=t^2-c=\N(z_0)$ and $\theta=t^2+c$, so that $u_0=\bar z_0/z_0=(\theta-2tX)/\nu$. Put $V_i=u_0^{\,i}+u_0^{-i}\in\Z/n$ and $P=V_1=2\theta/\nu$. From $V_iV_j=V_{i+j}+V_{i-j}$,
\[V_{2i}=V_i^2-2,\qquad V_{2i+1}=V_iV_{i+1}-P,\qquad V_{2i+2}=V_{i+1}^2-2 ,\]
and the pair $(V_i,V_{i+1})$ is carried through the bits of the exponent $m$ with one modular square and one modular product per bit; a power in $\Rg$ needs about twice that. If $u_0^{\,m}=\alpha+\beta X$, then $V_m=2\alpha$ and the coefficient of $1$ in $u_0^{\,m+1}$ is $(\alpha\theta-2tc\beta)/\nu=V_{m+1}/2$, hence
\[\alpha=\frac{V_m}{2},\qquad\beta=\frac{\theta V_m-\nu V_{m+1}}{4ct}.\]
The divisions are by integers below $2^{32}$ (since $t,|c|<4096$), and the formulas hold in $\Rg$ for every odd $n$ for which these integers are units. Since $\nu$ and $c$ have Jacobi symbol $-1$, only $t$ can fail to be a unit. If $\gcd(t,n)>1$, then for $n>2^{64}$ this is a proper factor and the answer is ``composite''; for smaller $n$ the program computes the power in $\Rg$ instead.

\paragraph{Planner.} The choices that step 5 leaves open are made by a cost model in units of one Miller--Rabin round: scalar chain 0.84; torus chain by the ladder 1.85, or 2.15 as a power in $\Rg$; one power of $z_0$ giving both chains, in the option of the order of work, 2.15; ring round 2.65 with scalar anchors only and 3.0 with anchors on both sides; scalar round 1. With the anchors that survived, the program searches $1\le R\le12$, $0\le r\le40$ for the cheapest plan with $e\ge k$, drops the largest anchored primes as long as the plan does not get more expensive, and hands over to SQFT3 if the plan costs more than that test. The search runs in floating point; a plan is used only after the exact evaluation of $e$ confirms $e\ge k$. None of these decisions enters the proof: Theorems~\ref{thm:main} and~\ref{thm:refined} hold for whatever anchors and round counts are finally used, because they are functions of $n$.

\paragraph{Randomness.} The bound is over the coins of the rounds, which the program takes from the operating system's generator. A seeded generator is available for tests and timings; the program then states that no bound is certified.

\section{How the statements and the program were checked}\label{sec:checks}

The paper has not been refereed. We list what was done instead. The checks were run on the program that is measured in Section~\ref{sec:measure}; the author's scripts are in the repository.

\begin{itemize}[leftmargin=2em]
\item \emph{The counting lemmas.} Scripts enumerate every element of the group or ring for small moduli and compare the number of accepted elements with the formulas: Lemma~\ref{lem:scalar} with equality in 474 configurations; Lemma~\ref{lem:ring} as implemented, with the Jacobi condition and the odd powers at 2, in 142 configurations (in 30 of them the number of accepted elements equals $\tfrac12|H|D^{1-\omega}$, so that the bound is attained on the units of non-residue norm); the exact count of Remark~\ref{rem:exact} on 2\,023 anchor tuples; Lemma~\ref{lem:DF} on 491\,784 pairs $(n,(\chi_i))$.
\item \emph{The acceptance sets of the program itself.} The program has a mode that takes a small modulus $n$ and a plan, puts \emph{every} scalar base and \emph{every} element of $\Rg$ through the acceptance code of the rounds, and prints the counts. For 1\,419 odd composite non-squares below 4000, every admissible fixed base (bases up to 300 for $n>700$), 17 sets of options and two targets, 1\,484 distinct plans reach the random rounds. For 987 of them (every plan with $n<700$, up to 80 plans per refinement above, and ten plans found by the reviewers) the exact probability of ``probable prime'' under the sampling of the program (numerator: accepted elements; denominator: the whole sample set, with non-units) was compared with $2^{-e}$ and with the lemmas of Sections~\ref{sec:bound} and~\ref{sec:refine}: no violation, and in the plans with condition (iii$^+$) the count of Lemma~\ref{lem:dyadic} is attained on the units of non-residue norm. Among these plans 184 use anchors of partial order and 112 use condition (iii$^+$); a root can be learnt (Section~\ref{sec:learn}) in 11 and is learnt in 3; torus anchors occur in 23. The counted plans have anchors only at 2, 3, 5 and 7, and no plan of the option that starts with the ring chain reached the random rounds for a composite below 16\,000.
\item \emph{Primes and composites of full size.} The 848 primes of the measurement panel and of the tuning panel of Section~\ref{sec:measure} are accepted with $e\ge k$ under ten sets of options and two targets (16\,960 decisions). No prime is rejected and no composite is accepted among: every odd $n<10^5$ with trial division switched off; 127 certified test vectors (primes, Carmichael numbers, prime powers, strong pseudoprimes to many bases); 967 composites constructed so that the fixed chains pass more often than for random composites (products of primes $p$ with $p-1\mid n-1$, and similar families), in 80 sets of options; and 6\,725 primes of special shapes (Proth, Mersenne, factorial and primorial primes, large powers of 2 in $n\mp1$).
\item \emph{Reviews.} Codex (OpenAI) and Gemini (Google) refereed the proof notes and the conformance of an earlier version of the program. At the same place, the divisibility argument for the second bound of Lemma~\ref{lem:dyadic}, one of them found a gap and the other an unclear passage; the argument was completed. They also made remarks on wording and on two eligibility conditions of the planner, which were worked in. Seven further instances of Claude (Anthropic), the system that wrote the test, each working alone, wrote their own enumerations (62\,867 cases of anchors of partial order for all odd composite non-squares below 300\,000; 371 million ring elements for condition (iii$^+$)), a white-box harness around the membership code (30 million queries), sanitizer instruments, tests on special primes, and a second implementation of the whole test in Python from the proof notes without the C source, which reproduces every count line of the program. The trace ladder and the reduced fixed chains were introduced after these reviews; the reviewers' Python implementation, their harnesses for the membership code and for the ladder, and their special inputs were then rerun on the final program with no disagreement. The program runs clean under the address and undefined-behaviour sanitizers. Finally, drafts of this paper were read by eight further instances of Claude and by Codex and Gemini, which re-derived the proofs, checked Lemmas~\ref{lem:anchor} to~\ref{lem:dyadic} by enumeration on small moduli, recomputed every table from the raw timing lines and checked the citations; their corrections are included.
\end{itemize}

\section{Measurements}\label{sec:measure}

\paragraph{Setup.} Apple M5 Max, one core per process, portable C with GMP 6.3.0; no vector arithmetic. All three tests (A4, Miller--Rabin, SQFT3) use the same scalar Montgomery kernel; a modular squaring costs 0.86 to 0.94 of a modular product in it. The inputs are random primes: uniform odd integers with the top bit set were drawn from a seeded generator, and those without prime factors up to 97 that version~1 of A4 accepted at $2^{-128}$ were kept, 100 at each of 512, 1024, 2048 and 4096 bits and 24 at 8192 bits. \CERTSENTENCE{} This measurement panel was drawn after version~1 was frozen; the constants of version~1's planner were tuned on a second panel of the same sizes (the tuning panel), which is not used here. The present program, version~2, was developed after the measurement panel was drawn and was compared with version~1 on it; its planner uses the constants of version~1 and one more, the estimate 1.85 for the ladder. For each input the whole decision is timed three times, together with 16 Miller--Rabin rounds with uniform bases and SQFT3 at the same target, in rotated order, and medians are kept. The unit is the time of the 16 Miller--Rabin rounds divided by 16, and the columns for Miller--Rabin with a proven bound are 64 and 128 times that unit. The time of A4 covers everything: trial division, tables, sampling and the rounds. Three such timing processes (this program, its option of Section~\ref{sec:impl}, and version~1) ran at the same time on three cores, and the load average was 2 to 5 on 18 cores.

\begin{table}[ht]
\centering
\begin{tabular}{rrrrrrrrr}
\toprule
bits & target & mean & median & 90th pct. & max & SQFT3 & \MR/A4 & SQFT3/A4\\
\midrule
512 & $2^{-128}$ & 7.71 & 6.73 & 11.08 & 19.3 & 25.7 & 8.3 & 3.3\\
1024 & $2^{-128}$ & 6.89 & 5.98 & 9.98 & 22.9 & 23.7 & 9.3 & 3.5\\
2048 & $2^{-128}$ & 5.38 & 4.79 & 7.16 & 12.8 & 21.6 & 11.9 & 4.0\\
4096 & $2^{-128}$ & 5.43 & 5.31 & 7.42 & 14.5 & 19.9 & 11.8 & 3.7\\
8192 & $2^{-128}$ & 5.45 & 4.23 & 7.34 & 16.2 & 19.3 & 11.7 & 3.5\\
\midrule
512 & $2^{-256}$ & 11.51 & 10.02 & 18.29 & 28.1 & 47.7 & 11.1 & 4.1\\
1024 & $2^{-256}$ & 10.24 & 8.24 & 16.83 & 43.3 & 44.1 & 12.5 & 4.3\\
2048 & $2^{-256}$ & 7.62 & 6.65 & 11.65 & 21.0 & 39.8 & 16.8 & 5.2\\
4096 & $2^{-256}$ & 7.90 & 7.34 & 11.09 & 24.0 & 36.6 & 16.2 & 4.6\\
8192 & $2^{-256}$ & 7.97 & 6.22 & 12.21 & 27.9 & 35.5 & 16.1 & 4.5\\
\bottomrule
\end{tabular}
\caption{Cost of one decision of A4 on primes, in Miller--Rabin rounds (mean, median, 90th percentile, maximum over the panel), the cost of SQFT3 with 8 and 15 rounds in the same unit, and the ratios of total times over the panel. \MR/A4 compares with 64 Miller--Rabin rounds at $2^{-128}$ and 128 rounds at $2^{-256}$.}
\label{tab:primes}
\end{table}

\paragraph{Primes.} Table~\ref{tab:primes} gives the results. In absolute terms a decision at $2^{-128}$ took 0.25, 1.1, 6.3, 51 and 403 milliseconds on average at 512, 1024, 2048, 4096 and 8192 bits, and one Miller--Rabin round 0.032, 0.16, 1.18, 9.4 and 74 milliseconds. A4 was faster than SQFT3 on 423 of the 424 primes at each target. The typical plan is the scalar chain, one ring round and one scalar round: at 2048 bits and $2^{-128}$, 43 of the 100 inputs have this plan, 23 have one ring round and no scalar round, 19 have one ring round and two scalar rounds, and the median of the verified order in use is 18 bits. The cost in Miller--Rabin rounds falls with the size of $n$ up to 2048 bits because the bound of trial division, and with it the supply of anchors, grows with $\log n$, and because the fixed overheads shrink in proportion. The most expensive inputs are those with few small prime factors in $n^2-1$. They are finished with many rounds (for instance one ring round and 24 scalar rounds with $d=6$, 28 Miller--Rabin rounds, at 512 bits and $2^{-256}$; or 5 to 10 ring rounds at 4096 and 8192 bits), or handed to SQFT3: one of the 424 inputs, at 1024 bits, was handed to SQFT3 at both targets, and it gives the maxima 22.9 and 43.3 of Table~\ref{tab:primes} and the only case in which SQFT3 was faster.

\paragraph{Composites.} For 24 products of two random primes of equal size at each of 1024, 2048 and 4096 bits, A4 answered ``composite'' in 0.98, 0.93 and 0.92 of the time of one Miller--Rabin round, and SQFT3 in 0.89, 0.86 and 0.87. Here the unit is the time of a Miller--Rabin call that stops at its first witness, that is one round (\texttt{python3 data/table.py reject semi-v2} prints these figures). The difference is the scan of $n\mp1$ for small primes, which A4 makes before its first exponentiation. A composite that passes the fixed chains is rare: with the default options at $2^{-128}$, 10 of the 967 constructed composites of Section~\ref{sec:checks} reached a random round (over 80 sets of options, 708 of 77\,360 decisions).

\paragraph{Special inputs.} Inputs with a very smooth $n-1$ or $n+1$ cost more than random primes, because every listed prime needs its component of the fixed chain: the factorial prime $166!-1$ (990 bits) takes 23 Miller--Rabin rounds and $340!+1$ takes 7. A safe prime $n=2q+1$ has no anchor on the $n-1$ side beyond 2 and depends on $n+1$.

\paragraph{Context.} In our arithmetic SQFT3 with 8 rounds costs 19 to 26 Miller--Rabin rounds; by the operation count of its author it is 17~\cite[Theorem~18]{Seysen05}, the difference being the cost of a multiplication in $\Rg$ relative to a modular squaring. SQFT3 needs whole rounds and so delivers $2^{-142}$ and $2^{-271}$ for the two targets. Baillie--PSW, with no proven bound, took 0.11, 0.46, 3.2, 21 and 127 milliseconds on average in FLINT's implementation~\cite{FLINT} (one thread, median of seven runs per prime, on the same primes and machine), that is 3.3, 2.8, 2.7, 2.2 and 1.7 Miller--Rabin rounds; A4 at $2^{-128}$ took 2.0 to 3.2 times as long. Even the cheapest plan of A4, the scalar chain and one ring round, is estimated at 3.5 rounds by the cost model of Section~\ref{sec:impl} and was measured at 3.2 to 5.2 rounds on the primes that received it, because trial division and the tables are paid on every input; the torus chain and the further scalar rounds pay for the proven bound. A proof of primality is a different task. \ECPPSENTENCE{}

\section{Related work}\label{sec:related}

\emph{Anchors.} Lemma~\ref{lem:anchor} for full anchors is the theorem of Pocklington~\cite{Pocklington14} in the form of Brillhart, Lehmer and Selfridge~\cite{BLS75}, with its analogue for $n+1$; Lenstra~\cite{Lenstra85} gives the general statement for roots of unity in extensions of $\Z/n$. These works use the condition to prove primality when the verified part of $n\mp1$ is large. We use it to bound an error when it is small.

\emph{Scalar rounds.} Berrizbeitia and Berry~\cite{BB00} test a base against a verified primitive root of unity of order $r\mid n-1$; they treat roots whose order is below the full power of $q$ in $n-1$ and count the liars exactly~\cite[Definition~2.1, Lemma~2.8, Proposition~2.9]{BB00}, and they discuss obtaining the root from a first base and using several small primes~\cite[Sections~3.1--3.2]{BB00}. Our scalar round tests one power $b^{(n-1)/q^\kappa}$ per prime; Lemma~\ref{lem:scalar} counts it exactly, and the example of Section~\ref{sec:test} shows that with the anchor at 2 alone it is not comparable with a Miller--Rabin round. A test with one power per round at a reduced order, after a first element has certified the local Sylow groups, is described by Damg{\aa}rd and Frandsen, who note that it applies to Miller--Rabin~\cite[Section~3.1]{DF06}. Browkin's Sylow $p$-pseudoprimes~\cite{Browkin04} impose the same kind of membership at several primes of $n-1$ at once, without a verified root and without an error bound.

\emph{Reference roots from a fixed base.} M\"uller~\cite{Mueller03} computes a reference cube root from the fixed base $\pm3$ before the random rounds for $n\equiv3\bmod4$ (his test for $n\equiv1\bmod4$ is~\cite{Mueller01}), and Seysen's test starts with one exponentiation of a fixed base that yields an eighth root of unity~\cite{Seysen05}. Damg{\aa}rd and Frandsen take their root of order 24 from the first random element. We extend the fixed-base construction to every small prime of $n-1$ and $n+1$.

\emph{Ring rounds.} Where our anchors give $D=8$, the ring round is Seysen's round, including the sampling of elements with non-residue norm and the count of odd powers at the prime 2. Where they give $D=24$, it is a later iteration of the test of Damg{\aa}rd and Frandsen, whose factor $24^{1-\omega}F$ per iteration is our Lemma~\ref{lem:ring}; their bound for $t$ iterations carries a further factor $4^{\omega-1}$ from the first iteration, which takes the root of order 24 from a random element, and this is the 256 in $256/331776^t$. Damg{\aa}rd and Frandsen remark that 24 may be replaced by a larger $2^i3^j$ dividing $n^2-1$~\cite[remark after Theorem~18]{DF06}. Our lemma adds the primes $q\ge5$, the separation of the two sides of $n$ and tested levels below the full prime power. At the prime 2 these tests are stronger: they use a root of order 8 for every $n$, while our 2-part is $2^{\kappa^*}$ from one side of $n$, which is 4 for $n\equiv3\bmod8$ and for $n\equiv5\bmod8$ without Section~\ref{sec:dyadic}; for $n\equiv3\bmod4$ we have no analogue of Section~\ref{sec:dyadic}. SQFT3 also collects a cube root from its random rounds; our Section~\ref{sec:learn} does the same for one small prime of $n-1$ in the scalar rounds.

\emph{The bound.} The case distinction of Theorem~\ref{thm:main}, with kernel estimates for at most four prime factors and the exponent 4 for five or more, is that of the worst-case theorems of~\cite{DF06,Seysen05} with $D$ in place of 24. New is that anchored scalar rounds enter the same exponent as the Frobenius rounds, with weight $(\Omega-1)\log_2d$, and that the exponent is computed for the given $n$ from the verified orders on both sides.

\emph{Other routes.} Couveignes, Ezome and Lercier~\cite{CEL12} work in a cyclic extension of degree about $\sqrt k$ and reach error $2^{-k}$ at an asymptotic cost of $k^{1/2+o(1)}$ Miller--Rabin rounds. Their test is the product of $r$ Miller--Rabin rounds and one test in the extension, under one error bound, and the extension is built on a root of unity of exact order $d_{\mathrm{kum}}\mid n^{d_{\mathrm{cyc}}}-1$, taken from a random element and verified by the unit test at every prime of $d_{\mathrm{kum}}$~\cite[Sections~3 and~5]{CEL12}. For $d_{\mathrm{cyc}}\le2$ these are roots of order dividing $n^2-1$, as our anchors are; they serve there to construct a Kummer extension, here as references for the rounds. Their algorithm also chooses its parameters for the given $n$ from a cost model and falls back to Miller--Rabin when that is cheaper. We have not measured it; their asymptotic cost grows more slowly in $k$ than ours, which is linear in $k$, so beyond some target their method should be cheaper; we do not know from which target on. Zhang's one-parameter quadratic test~\cite{Zhang02} and Grantham's test~\cite{Grantham98} have errors of $1/119726$ and $1/7710$ per round after trial division, at four and three Miller--Rabin rounds.

\section{Open questions}

The exponent 4 is the obstacle (Section~\ref{sec:limit}). Any argument that excludes squarefree $n$ with five prime factors $p$, all with $p^2-1\mid n-p$, or that bounds the Frobenius kernel for five and six prime factors as Lemma~\ref{lem:DF} does for four, would lower the 32 bits and with them the cost. A second question is the use of anchors in extensions of higher degree $m$, where $n^m-1$ supplies more small primes, in the direction of~\cite{CEL12,Lenstra85}. Finally the measurements here are for scalar arithmetic; the rounds of one decision are independent exponentiations modulo the same $n$ and are suited to vector units.

\section*{Code and data}

\sloppy
The program described and measured here is \nolinkurl{speedup/anchor4/v2/a4v2.c} at \repo{}, commit \commit; the file is identical to the one of commit \texttt{bf6d95c} (full hash \texttt{bf6d95cf30b94ec3}\allowbreak\texttt{ec1e97493caaebfd77483405}), on which the measurements were made. In \nolinkurl{speedup/anchor4/v2}, \texttt{python3 data/table.py primes v2} prints Table~\ref{tab:primes} and \texttt{python3 data/table.py reject semi-v2} the composite figures of Section~\ref{sec:measure}; the timings of Baillie--PSW and of the elliptic-curve prover are in \nolinkurl{results/bpsw_flint_1worker.txt} and \nolinkurl{results/ecpp_flint_1worker.txt}. The same commit holds the proof notes, the author's scripts of Section~\ref{sec:checks}, the inputs and the timing lines. The reviewers' scripts and logs are in the history at commit \texttt{537f7fa} (directory \nolinkurl{speedup/anchor4/v2/review}), together with later experimental additions to the program that are not described here. \CERTLOC{}
\fussy

\section*{Acknowledgements and use of AI systems}

This work was carried out with AI systems under the direction of the author, who is responsible for its content. The test, its proofs, the program and this text were written by Claude (Anthropic). Codex (OpenAI) proposed the following refinements for this test and first implemented them in its program: the anchors of partial order, the condition for the full 2-part, the learning step, the single terminal test and the idea of a ladder for the torus chain; the underlying ideas are those of the works cited in Section~\ref{sec:refine}. Codex and Gemini (Google) acted as referees of the proof notes, of the program and of drafts of this paper, and further instances of Claude as reviewers, as described in Section~\ref{sec:checks}.

\end{document}